\documentclass[12pt]{amsart}
\usepackage[top=1in, bottom=1in, left=1in, right=1in]{geometry}
\usepackage{amsmath}
\usepackage{amssymb}
\usepackage{amsthm}
\usepackage{color}
\usepackage{graphicx} 
\usepackage{indentfirst}
\usepackage{mathtools}
\usepackage{times}
\usepackage[utf8]{inputenc}
\usepackage[colorlinks=true]{hyperref}
\hypersetup{colorlinks=true, citecolor=green, linkcolor=green, filecolor=magenta, urlcolor=cyan}
\usepackage[shortlabels]{enumitem}

\newtheorem{theorem}{Theorem}[section]

\newtheorem{lemma}[theorem]{Lemma}

\theoremstyle{remark}

\numberwithin{equation}{section}

\allowdisplaybreaks[2]
\begin{document}
\title[Series for odd zeta values]{Series representations for odd Riemann zeta values via variable-exponent beta integrals}
\author{Stylianos Dimitriadis}
\address{Department of Physics, Aristotle University of Thessaloniki, Thessaloniki, Greece}
\email{sdimitrg@physics.auth.gr}
\date{December 14, 2026}
\begin{abstract}
For each positive integer \(n\), we prove the identity
\[
 (2-4^{-n})\zeta(2n+1)
 =\sum_{s=1}^{n}
   \frac{(-1)^{n-s}\pi^{2n-2s}}{(2n-2s+1)!}\,U_s ,
\]
where \(U_s\) is the absolutely convergent nested sum
\[
 U_s=\sum_{1\le r_s\le\cdots\le r_1<\infty}
 \frac{4^{r_s}}{\binom{2r_s}{r_s}\prod_{i=1}^{s} r_i^2}
 \left(\sum_{j=r_s+1}^{2r_s}\frac1j-\log 2+
                  \sum_{i=1}^{s}\frac1{r_i}\right).
\]
The proof combines the Fourier evaluation of a logarithmic sine moment
with a recurrence for normalized beta integrals differentiated in the
sine exponent. We compare the first four specializations with known
inverse-binomial evaluations.
\end{abstract}
\maketitle

\section{Introduction}\label{sec:main}

Inverse-binomial sums provide a way to express special values of the
Riemann zeta function in terms of binomial coefficients and harmonic
numbers. Familiar examples include the alternating series for
\(\zeta(3)\) and \(\zeta(5)\) discussed by Borwein and Bradley
\cite{borwein}. Harmonic weights occur in the work of Davydychev and
Kalmykov \cite{davydychev}, and nested inverse-binomial sums are studied
by Akhilesh \cite{akhilesh} and by Xu and Zhao \cite{xu}. Generating
functions for odd zeta values also appear in
\cite{borwein,pilehrood}. For general background on the Riemann zeta
function, see Iwaniec and Kowalski \cite{iwko}.

We obtain a family of series in which the binomial coefficient sits at
the smallest index and the harmonic weight depends on all indices.
The construction starts with a logarithmic sine moment. Its Fourier
evaluation and a recurrence for the corresponding sine-power moments
give two expressions for the same quantity. This recurrence explains
both the ordering of the indices and their multiplicities.

For \(s\ge1\), write
\begin{equation}\label{eq:depth-sum}
 U_s=\sum_{1\le r_s\le\cdots\le r_1<\infty}
 \frac{4^{r_s}}{\binom{2r_s}{r_s}\prod_{i=1}^{s}r_i^2}
 \left(\sum_{j=r_s+1}^{2r_s}\frac1j-\log 2+
                  \sum_{i=1}^{s}\frac1{r_i}\right).
\end{equation}
The weak inequalities include repeated indices.

\begin{theorem}\label{thm:main}
For every integer \(n\ge1\),
\begin{equation}\label{eq:main}
 (2-4^{-n})\zeta(2n+1)=
 \sum_{s=1}^{n}\frac{(-1)^{n-s}\pi^{2n-2s}}{(2n-2s+1)!}\,U_s.
\end{equation}
The multiple series defining each \(U_s\) converges absolutely.
\end{theorem}

\subsection*{Relation to previous work}\label{sec:related}
Coppo and Candelpergher \cite[Eq.~(8)]{coppo} represent the same
normalized odd zeta values using modified Bell polynomials in odd
harmonic sums. In their formula the harmonic sums have a common upper
index and the binomial coefficient uses that index. In
\eqref{eq:depth-sum}, the harmonic weight also sees the intermediate
indices and the binomial coefficient uses the innermost one.
The first case \(n=1\) follows from Raghava \cite[Eq.~(3.8)]{raghava}
at angle \(\pi\), after subtracting a logarithmic term. For general
\(n\), Raghava's angle formulas \cite[Theorem~3.1]{raghava} also recover
the generating function of the normalized odd zeta values.
Section~\ref{sec:cases} gives the exact relation between the generating
functions and compares the first four specializations.

The moment used in the proof belongs to the family of generalized
log-sine integrals studied by Borwein and Straub \cite{straub}.
Orr \cite[Theorem~3.1 and Eq.~(24)]{orr} treats the corresponding
sine-power moments and differentiates in the exponent. The substitution
\(x=2u\) identifies our integral \(I_n(a)\) with
\(2^{2n+1}\int_0^{\pi/2}u^{2n}\sin^a u\,du\).
Shalev \cite{shalev} relates log-sine integrals to polylogarithmic
generating functions and parametric inverse-binomial sums.
Here the normalization by the zeroth sine moment makes it possible
to iterate the exponent shift directly. The derivative of the product
from that iteration accounts for the factor \(2-4^{-n}\).

\subsection*{Notation}
We use \(\log\) for the natural logarithm and
\(\zeta(p)=\sum_{m\ge1}m^{-p}\) for \(p>1\).
For a formal series \(G(t)\), the notation \([t^j]G(t)\) denotes
its coefficient of \(t^j\).

\subsection*{Acknowledgements}
I would like to express my sincere gratitude to Stelios Sachpazis
for his valuable guidance and thoughtful suggestions on the structure
and presentation of my first research paper. His advice has been
especially helpful in learning how to organize and present a
mathematical manuscript. I also thank Dimitrios Betsakos for taking
the time to read the manuscript and for putting me in contact with
Stelios Sachpazis. Finally, I am deeply grateful to my supervisor,
Dr. Vasilis K. Oikonomou, for his constant encouragement, support, and
confidence in me throughout my academic journey.

\section{Proof of the main theorem}\label{sec:proof}
\subsection{Fourier evaluation}
For \(n\ge0\), set \(L_n=\int_0^\pi x^{2n}\log(2\sin(x/2))\,dx\).
In the generalized log-sine notation of Borwein and Straub
\cite[Sec.~1, Eq.~(1)]{straub}, this is
\(L_n=-\operatorname{Ls}_{2n+2}^{(2n)}(\pi)\).
\begin{lemma}[Fourier evaluation]\label{lem:fourier}
We have \(L_0=0\). For \(n\ge1\),
\begin{equation}\label{eq:fourier}
\frac{L_n}{\pi(2n)!}=\sum_{s=1}^n
\frac{\pi^{2n-2s}}{(2n-2s+1)!}(-1)^{s-1}
(1-4^{-s})\zeta(2s+1).
\end{equation}
\end{lemma}
\begin{proof}
We use the classical log-sine Fourier expansion
\cite[Eq.~(11)]{baileyfourier}. To justify its integration against
\(x^{2n}\), we first work with its Abel regularization.
For \(0<\rho<1\), integrate the geometric series for \(1/(1-z)\) from \(0\) to \(z\) and take real parts at \(z=\rho e^{ix}\). This yields
\[
\log|1-\rho e^{ix}|=-\sum_{m=1}^{\infty}\frac{\rho^m\cos(mx)}m.
\]
At fixed \(\rho\), the sum converges uniformly by comparison with \(\sum_m\rho^m/m\). For \(1/2\le\rho<1\),
\[
2\sin^2(x/2)\le(1-\rho)^2+4\rho\sin^2(x/2)
  =|1-\rho e^{ix}|^2\le4 .
\]
On \(0<x\le\pi\), concavity gives \(\sin(x/2)\ge x/\pi\). Thus the logarithm is bounded in absolute value by \(C+|\log x|\), with \(C\) independent of \(\rho\). Multiplication by \(x^{2n}\) preserves integrability. Dominated convergence therefore recovers \(L_n\) as \(\rho\) tends to \(1\).

Write \(J_n(m)=\int_0^\pi x^{2n}\cos(mx)\,dx\), where \(m\ge1\) is an integer. Then \(J_0(m)=0\), and for \(n\ge1\)
\begin{align*}
J_n(m)&=-\frac{2n}{m}\int_0^\pi x^{2n-1}\sin(mx)\,dx,\\
\int_0^\pi x^{2n-1}\sin(mx)\,dx
 &= -\frac{\pi^{2n-1}(-1)^m}{m}+\frac{2n-1}{m}J_{n-1}(m).
\end{align*}
The first boundary term vanishes at both ends because the sine vanishes. The second boundary term at zero vanishes because \(2n-1>0\). Substitution gives
\[
 J_n(m)=\frac{2n\pi^{2n-1}(-1)^m}{m^2}
         -\frac{2n(2n-1)}{m^2}J_{n-1}(m).
\]
After \(s-1\) substitutions, the multiplier on \(J_{n-s+1}(m)\) is
\((-1)^{s-1}(2n)!/[m^{2s-2}(2n-2s+2)!]\).
Multiplying this by the boundary term of \(J_{n-s+1}(m)\)
cancels the factor \(2n-2s+2\) in the factorial. Summing the resulting
terms until the remainder is a multiple of \(J_0(m)=0\) gives
\[
J_n(m)=(-1)^m(2n)!
  \sum_{s=1}^n\frac{(-1)^{s-1}\pi^{2n-2s+1}}{(2n-2s+1)!\,m^{2s}}.
\]
Indeed, the \(s\)-th term uses \(s-1\) factors from the recurrence and one boundary term, giving the product \((2n)!/(2n-2s+1)!\). For fixed \(n\), \(|J_n(m)|/m\le C_n/m^3\), so the termwise limit as \(\rho\) tends to \(1\) is justified. More explicitly, uniform convergence at fixed \(\rho\) gives the
integral as \(-\sum_{m\ge1}\rho^mJ_n(m)/m\). The two dominated limits give
\[
\frac{L_n}{\pi(2n)!}
=\sum_{s=1}^n\frac{(-1)^{s-1}\pi^{2n-2s}}{(2n-2s+1)!}
 \sum_{m\ge1}\frac{(-1)^{m-1}}{m^{2s+1}}.
\]
The alternating sum is the full zeta series minus twice its even terms,
\[
 \sum_{m\ge1}\frac{(-1)^{m-1}}{m^{2s+1}}
 =\zeta(2s+1)-2\sum_{j\ge1}\frac{1}{(2j)^{2s+1}}
 =(1-4^{-s})\zeta(2s+1).
\]
Substitution establishes \eqref{eq:fourier}.
For \(n=0\), all cosine integrals are zero, so \(L_0=0\).
\end{proof}

\subsection{Variable-exponent integrals}
Polynomial moments of sine powers and differentiation in the exponent
also occur in Orr \cite[Theorem~3.1 and Eq.~(24)]{orr}.
For real \(a>-1\), define
\[
I_n(a)=\int_0^\pi x^{2n}\sin^a(x/2)\,dx,\qquad
B(a)=I_0(a),\qquad Q_n(a)=\frac{I_n(a)}{B(a)} .
\]
\begin{lemma}[Normalized sine moments]\label{lem:moments}
The functions \(Q_n\) are differentiable for \(a>-1\). They satisfy
\eqref{eq:initial}, and for \(a>1\) they satisfy \eqref{eq:decay}
and the recurrence \eqref{eq:rec} when \(n\ge1\).
The beta factors at positive even exponents satisfy \eqref{eq:beta}.
\end{lemma}

\begin{proof}
The substitution \(y=\sin^2(x/2)\) gives the beta integral
\(B(a)=\int_0^1 y^{(a-1)/2}(1-y)^{-1/2}\,dy\). Euler's beta integral
\cite[Eq.~(5.12.1)]{dlmf} also gives
\[
 B(a)=\frac{\Gamma((a+1)/2)\Gamma(1/2)}{\Gamma((a+2)/2)}.
\]
On a compact interval of \(a\) whose lower endpoint is \(b>-1\), the inequalities \(x/\pi\le\sin(x/2)\le x/2\) give the bound \(C x^{2n+b}(1+|\log x|)\) for the differentiated integrand near zero. The absolute value of the differentiated integrand is uniformly bounded on each closed interval \([\varepsilon,\pi]\). The difference quotients have the same integrable majorant by the mean value theorem. Thus
\[
I_n'(0)=L_n-\log 2\,\frac{\pi^{2n+1}}{2n+1}.
\]
In particular, \(B(0)=\pi\) and \(B'(0)/B(0)=-\log 2\). In the quotient derivative, the terms containing \(\log 2\) cancel:
\[
 Q_n'(0)=
 \frac{L_n}{\pi}-\frac{\pi^{2n}\log 2}{2n+1}
                  +\frac{\pi^{2n}\log 2}{2n+1}.
\]
Direct integration at \(a=0\) gives \(Q_n(0)\), so
\begin{equation}\label{eq:initial}
Q_n(0)=\frac{\pi^{2n}}{2n+1},\qquad Q_n'(0)=\frac{L_n}{\pi}.
\end{equation}

For \(a>1\), put \(f(x)=\sin^a(x/2)\). Direct differentiation gives
\[
4f''(x)=a(a-1)\sin^{a-2}(x/2)-a^2f(x).
\]
Since \(a>1\), the derivative vanishes at both endpoints and \(f''\) is integrable near zero. Integrating gives \(B(a)/B(a-2)=(a-1)/a\). Applying this ratio at \(a=2,4,\dots,2r\) and differentiating the logarithm of the ratio give, respectively,
\begin{align}
\frac{\pi}{B(2r)}&=\prod_{j=1}^r\frac{2j}{2j-1}
  =\frac{4^r}{\binom{2r}{r}},\notag\\
\frac{B'(2r)}{B(2r)}
 &= -\log 2+\sum_{j=1}^r\left(\frac1{2j-1}-\frac1{2j}\right)
 = \sum_{j=r+1}^{2r}\frac1j-\log 2. \label{eq:beta}
\end{align}
The final equality uses the sum over all integers from \(1\) to \(2r\) with twice the sum over even integers removed.

For \(n\ge1\), integrate \(x^{2n}f''(x)\) by parts twice. One may first integrate on \([\varepsilon,\pi]\) and take \(\varepsilon\) to zero. At \(\pi\), \(f(\pi)=1\) and \(f'(\pi)=0\). At zero, \(f(x)=O(x^a)\) and \(f'(x)=O(x^{a-1})\). The two boundary
expressions \(x^{2n}f'(x)\) and \(2nx^{2n-1}f(x)\) are therefore both
\(O(x^{2n+a-1})\) and vanish there. In full,
\[
 \int_0^\pi x^{2n}f''(x)\,dx
 =[x^{2n}f'(x)]_0^\pi-[2nx^{2n-1}f(x)]_0^\pi
   +2n(2n-1)\int_0^\pi x^{2n-2}f(x)\,dx.
\]
Consequently,
\[
\int_0^\pi x^{2n}f''(x)\,dx
=-2n\pi^{2n-1}+2n(2n-1)I_{n-1}(a).
\]
The same integral, multiplied by four, is
\(a(a-1)I_n(a-2)-a^2I_n(a)\).
Using \(a(a-1)B(a-2)=a^2B(a)\) gives
\[
 a^2B(a)\bigl(Q_n(a-2)-Q_n(a)\bigr)
 =-8n\pi^{2n-1}+8n(2n-1)B(a)Q_{n-1}(a).
\]
Changing signs and dividing by \(a^2B(a)\) yields
\begin{equation}\label{eq:rec}
Q_n(a)-Q_n(a-2)=\frac{8n}{a^2}
\left(\frac{\pi^{2n-1}}{B(a)}-(2n-1)Q_{n-1}(a)\right).
\end{equation}

We also need the limit of \(Q_n'(a)\). For \(0<y\le1\), the inequality \(\log u\le u-1\) at \(u=y^{-2}\) gives \(-\log y\le(y^{-2}-1)/2\). Applying this bound in the beta integral in its sine form gives
\[
0\le-\frac{B'(a)}{B(a)}
\le\frac12\left(\frac{B(a-2)}{B(a)}-1\right)=\frac{1}{2(a-1)} .
\]
Because \(0\le I_n(a)\le\pi^{2n}B(a)\) and \(|I_n'(a)|\le\pi^{2n}|B'(a)|\), the quotient rule gives
\[
 |Q_n'(a)|\le \frac{|I_n'(a)|}{B(a)}
             +\frac{I_n(a)|B'(a)|}{B(a)^2}
 \le 2\pi^{2n}\frac{|B'(a)|}{B(a)}.
\]
The bound on \(-B'(a)/B(a)\) now yields
\begin{equation}\label{eq:decay}
|Q_n'(a)|\le \frac{\pi^{2n}}{a-1},\qquad a>1.
\end{equation}

\end{proof}

\subsection{Iteration and the origin of the nested indices}
Introduce the generating functions
\[
P(t)=\frac{\sinh(\pi t)}{\pi t}
=\sum_{n\ge0}\frac{\pi^{2n}t^{2n}}{(2n+1)!},\qquad
F(a,t)=\sum_{n\ge0}\frac{Q_n(a)}{(2n)!}t^{2n}.
\]
The value of \(P\) at zero is \(1\). Operations involving \(F\) can be taken coefficient by coefficient. Equations \eqref{eq:fourier} and \eqref{eq:initial} give
\begin{equation}\label{eq:Finitial}
F(0,t)=P(t),\qquad
\partial_aF(0,t)=P(t)\sum_{n\ge1}(-1)^{n-1}(1-4^{-n})\zeta(2n+1)t^{2n}.
\end{equation}
The second equality follows by multiplying the two series and matching the terms with indices \(n-s\) and \(s\) in \eqref{eq:fourier}.

\begin{lemma}[Finite iteration and its coefficients]\label{lem:iteration}
For \(|h|<1\) and \(k\ge1\), the recurrence of Lemma~\ref{lem:moments}
yields \eqref{eq:iter}. The differentiated finite sum has coefficients
given by \eqref{eq:coeff}.
\end{lemma}

\begin{proof}
Let \(|h|<1\), put \(a=2k+h\) for \(k\ge1\), and set \(w_k=(k+h/2)^{-2}=4/a^2\). Divide \eqref{eq:rec} by \((2n)!\), multiply by \(t^{2n}\), and sum over \(n\ge1\). The two identities
\[
\frac{8n}{a^2(2n)!}=\frac{w_k}{(2n-1)!},\qquad
\frac{8n(2n-1)}{a^2(2n)!}=\frac{w_k}{(2n-2)!}
\]
show how the two terms on the right yield \(w_k t^2P(t)\pi/B(a)\) and \(-w_k t^2F(a,t)\). The constant terms on the left cancel because \(Q_0(a)=1\). Therefore
\[
(1+w_k t^2)F(2k+h,t)
=F(2k-2+h,t)+P(t)\frac{\pi w_k t^2}{B(2k+h)}.
\]
Write the iterated equation as
\begin{align}
F(2k+h,t)&=E_k(h,t)F(h,t)+P(t)S_k(h,t),\label{eq:iter}\\
E_k(h,t)&=\prod_{j=1}^k(1+w_jt^2)^{-1},\notag\\
S_k(h,t)&=\sum_{r=1}^k\frac{\pi w_rt^2}{B(2r+h)}
                        \prod_{j=r}^k(1+w_jt^2)^{-1}.\notag
\end{align}
To verify the iteration, start with \(E_0=1\) and \(S_0=0\). The step from \(k-1\) to \(k\) divides every previous term by \(1+w_kt^2\) and adds a term with \(r=k\) in \(S_k\). This proves \eqref{eq:iter} by induction.

For \(s\ge1\), extracting \(t^{2s}\) from \(S_k\) first uses the factor \(w_rt^2\). For each \(j\) between \(r\) and \(k\), pick a power \((-w_jt^2)^{m_j}\) from the geometric series, where \(\sum_{j=r}^k m_j=s-1\). This choice is equivalent to taking \(s-1\) indices in decreasing order between \(k\) and \(r\), with \(j\) appearing \(m_j\) times, and appending \(r\). Thus each tuple \(k\ge r_1\ge\cdots\ge r_s\ge1\) occurs once, with sign \((-1)^{s-1}\). If some indices coincide, the corresponding \(w_j\) appears with its full multiplicity in the product.

At \(h=0\), \(w_j=j^{-2}\) and \((\partial_h w_j)/w_j=-1/j\). Also
\(\partial_h(\pi/B(2r+h))=-(\pi/B(2r+h))B'(2r+h)/B(2r+h)\).
Apply the product rule and \eqref{eq:beta}. If \([t^{2s}]\) denotes the coefficient of \(t^{2s}\), then
\begin{equation}\label{eq:coeff}
\begin{aligned}
{[t^{2s}]}\bigl(-\partial_hS_k(0,t)\bigr)
&=(-1)^{s-1}\!
\sum_{k\ge r_1\ge\cdots\ge r_s\ge1}
 \frac{4^{r_s}}{\binom{2r_s}{r_s}r_1^2\cdots r_s^2}\\
&\qquad\times\left(\sum_{j=r_s+1}^{2r_s}\frac1j-\log 2+
                    \sum_{i=1}^{s}\frac1{r_i}\right).
\end{aligned}
\end{equation}
For example, the tuple \((k,k,r)\) with \(r<k\) arises from the term
with initial index \(r\) and the quadratic power of \(w_k t^2\).
Its weight contains \(w_k^2w_r\). Dividing the derivative of that
weight by the weight itself at \(h=0\) gives \(-2/k-1/r\).
In general, each repeated index contributes once per occurrence.

\end{proof}

\subsection{Absolute convergence and the boundary term}
\begin{lemma}[Absolute convergence]\label{lem:convergence}
For each \(s\ge1\), the finite sum in \eqref{eq:coeff} tends to its
untruncated, absolutely convergent multiple series as \(k\to\infty\).
\end{lemma}

\begin{proof}
For \(r\ge1\), monotonicity of \(1/x\) on each interval \([j-1,j]\) gives
\[
0\le \log 2-\sum_{j=r+1}^{2r}\frac1j
\le \sum_{j=r+1}^{2r}\left(\frac1{j-1}-\frac1j\right)=\frac1{2r}.
\]
The binomial factor satisfies \(4^r/\binom{2r}{r}\le (4\pi/3)\sqrt r\). To see this, integrate \(\sin^{2r}(x/2)\) over the last \(1/\sqrt r\) units of \([0,\pi]\). On that interval \(\sin(x/2)=\cos((\pi-x)/2)\ge1-1/(8r)\), so Bernoulli's inequality yields \(\sin^{2r}(x/2)\ge3/4\). It follows that \(B(2r)\ge3/(4\sqrt r)\), and \eqref{eq:beta} gives the bound. The parenthesis in \eqref{eq:coeff} is bounded in absolute value by \(s+1\). For each individual tuple the absolute summand is bounded by
\[
 \frac{4\pi}{3}(s+1)
 \frac{1}{r_1^2\cdots r_{s-1}^2r_s^{3/2}},
\]
with the product up to \(s-1\) interpreted as \(1\) if \(s=1\).
Enlarging the sum to all positive integer tuples gives the product bound
\[
\frac{4\pi}{3}(s+1)
\left(\sum_{r=1}^{\infty}r^{-2}\right)^{s-1}\!
\left(\sum_{r=1}^{\infty}r^{-3/2}\right).
\]
This bound proves absolute convergence and justifies taking \(k\) to infinity in \eqref{eq:coeff} at each fixed \(s\).

\end{proof}

\begin{lemma}[Derivative of the product]\label{lem:product}
As \(k\to\infty\), \(E_k(0,t)\) tends coefficientwise to \(1/P(t)\),
and its exponent-shift derivative satisfies \eqref{eq:boundary}.
\end{lemma}

\begin{proof}
The product \(P(t)=\prod_{j=1}^{\infty}(1+t^2/j^2)\) is the standard Euler product for the hyperbolic sine \cite[Eq.~(4.36.1)]{dlmf}, at \(z=\pi t\).
For completeness, we give a Fourier derivation of this known product. The cosine series of \(\cosh(tx)\) on \([0,\pi]\) has constant term \(P(t)\) and coefficient \(2(-1)^j t\sinh(\pi t)/[\pi(t^2+j^2)]\) at frequency \(j\ge1\), obtained by integrating \(\cosh(tx)\cos(jx)\). Its even periodic extension is continuous and piecewise smooth, so the Fourier series gives the endpoint value at \(x=\pi\). For \(t>0\) this gives
\[
\pi\coth(\pi t)-\frac1t=\sum_{j\ge1}\frac{2t}{j^2+t^2}.
\]
On every bounded interval \(0\le t\le T\) the terms on the right are bounded by \(2T/j^2\). Integrate from \(0\) to \(t\), using \(\log P(0)=0\), to get \(\log P(t)=\sum_{j\ge1}\log(1+t^2/j^2)\). Exponentiation gives the product. For complex \(|t|\le q<1\), the absolute expansions of the reciprocal products are bounded by \(\prod_{j\ge1}(1-q^2/j^2)^{-1}<\infty\), and the corresponding tails converge uniformly. The product identity therefore holds also for the Taylor coefficients at zero.

At \(h=0\), \(E_k(0,t)\) tends coefficientwise to \(1/P(t)\). Since \(w_j'(0)=-j^{-3}\), the derivative of the logarithm of
the \(j\)-th reciprocal factor at zero is
\[
 -\frac{w_j'(0)t^2}{1+w_j(0)t^2}
 =\frac{t^2}{j(j^2+t^2)}.
\]
Equivalently, differentiating the product itself gives
\[
\partial_h E_k(0,t)=E_k(0,t)\sum_{j=1}^k\frac{t^2}{j(j^2+t^2)}.
\]
For \(|t|\le q<1\), the sum is absolutely and uniformly convergent as \(k\) tends to infinity, by comparison with \(q^2/[(1-q^2)j^3]\). Expanding \(1/(1+t^2/j^2)\) as a geometric series and using the same bound to exchange the two sums yields
\begin{equation}\label{eq:boundary}
P(t)\lim_{k\to\infty}\partial_hE_k(0,t)
=\sum_{s\ge1}(-1)^{s-1}\zeta(2s+1)t^{2s}.
\end{equation}
Indeed, the coefficient of \(t^{2s}\) in the \(j\)-th summand is
\((-1)^{s-1}j^{-(2s+1)}\). Summing over \(j\) gives the zeta value.
\end{proof}

\subsection{Completion of the proof}
\begin{proof}
Differentiate \eqref{eq:iter} at \(h=0\). Lemma~\ref{lem:convergence}
gives the coefficientwise limit of the differentiated finite sum, and
Lemma~\ref{lem:product} gives both product limits. By \eqref{eq:decay}, each coefficient of the derivative of its left-hand side tends to zero as \(k\) tends to infinity. At finite \(k\), the product rule reads
\[
 \partial_aF(2k,t)=
 E_k(0,t)\,\partial_aF(0,t)
 +\partial_hE_k(0,t)\,P(t)+P(t)\,\partial_hS_k(0,t).
\]
Here differentiation of \(F(2k+h,t)\) in \(h\) has no extra factor
because \(d(2k+h)/dh=1\). The coefficient of \(t^{2n}\) on the left
is bounded by \(\pi^{2n}/[(2n)!(2k-1)]\). The differentiated product
\(E_k(h,t)F(h,t)\) contributes
\(\lim E_k(0,t)\partial_aF(0,t)\) and
\(\lim\partial_hE_k(0,t)F(0,t)\).
Equations \eqref{eq:Finitial} and \eqref{eq:boundary} show that these two series have the same sign at every order and combine to give
\begin{equation}\label{eq:convolution}
\sum_{n\ge1}(-1)^{n-1}(2-4^{-n})\zeta(2n+1)t^{2n}
=P(t)\lim_{k\to\infty}\bigl(-\partial_hS_k(0,t)\bigr).
\end{equation}
On the right, the coefficient of order \(2n\) is the sum over \(1\le s\le n\) of the order \(2s\) coefficient in \eqref{eq:coeff} multiplied by \(\pi^{2n-2s}/(2n-2s+1)!\). At fixed \(s\) the sign on the right is \((-1)^{s-1}\).
Dividing this sign by \((-1)^{n-1}\) gives \((-1)^{n-s}\).
Dividing by the common sign \((-1)^{n-1}\) gives \eqref{eq:main}.
\end{proof}

\section{Comparisons and explicit cases}\label{sec:cases}
\subsection{Comparison with Coppo and Candelpergher}
Write \(w_k=4^k/[k^2\binom{2k}{k}]\). For \(j\ge1\), let
\(O_k^{(j)}=\sum_{i=1}^k(2i-1)^{-j}\). Define \(p_m(k)\) by
\[
\sum_{m\ge0}p_m(k)z^m=\prod_{i=1}^k\left(1-\frac{z}{2i-1}\right)^{-1}.
\]
This is the modified Bell-polynomial generating function of
\cite[Definition~1]{coppo} specialized to the odd harmonic numbers.
Setting \(m=2n\) in Coppo and Candelpergher \cite[Eq.~(8)]{coppo} and dividing by \(2n\) gives
\[
(2-4^{-n})\zeta(2n+1)=\frac1{4n}\sum_{k\ge1}w_k p_{2n-1}(k).
\]
For example, their series for \(31\zeta(5)/16\) is
\[
\frac1{48}\sum_{k\ge1}w_k
\left[(O_k^{(1)})^3+3O_k^{(1)}O_k^{(2)}+2O_k^{(3)}\right].
\]
In this expression all three harmonic sums end at the same outer index. In the depth-two term of \eqref{eq:main}, displayed explicitly below, the inverse binomial coefficient is evaluated at the smaller index \(r\le k\), and the differentiated weight contains both \(1/k\) and \(1/r\). Equation~\eqref{eq:iter} explains how these indices and their multiplicities arise.

\subsection{The first specialization and Raghava}
Let \(H_k=\sum_{j=1}^k j^{-1}\), with \(H_0=0\). At \(\phi=\pi\), Raghava \cite[Eq.~(3.8)]{raghava} gives
\[
\sum_{k\ge1}w_k(H_{2k}-H_{k-1})
=\tfrac74\zeta(3)+\tfrac{\pi^2}{2}\log 2.
\]
Since \(\sum_{k\ge1}w_k=\pi^2/2\) by \cite[Eq.~(21), \(k=1\)]{coppo}, this recovers the case \(n=1\) of \eqref{eq:main}. Raghava also gives generating functions for harmonic-weighted
inverse binomial sums \cite[Theorem~3.1]{raghava}.

\subsection{Generating-function comparison with Raghava}
\label{sec:raghava-comparison}
Denote by \(U_s\) the depth-\(s\) sum in \eqref{eq:depth-sum} and put
\(G(x)=\sum_{s\ge1}U_s x^{2s}\). Multiplying this series by
\(\sin(\pi x)/(\pi x)\) gives the finite coefficient combinations in
Theorem~\ref{thm:main}. Thus
\begin{equation}\label{eq:normalized-generating}
 \frac{\sin(\pi x)}{\pi x}G(x)
 =\sum_{n\ge1}(2-4^{-n})\zeta(2n+1)x^{2n}.
\end{equation}
This holds first as a formal identity. The zeta series on the right
converges for \(|x|<1\), and the factor on the left has an analytic
reciprocal on that disk. Consequently the Taylor series defining
\(G\) converges there as well.

Use the notation \(A_\phi,N_\phi,Z,C_\phi\) of Raghava
\cite[Eqs.~(3.1)--(3.3)]{raghava}. At \(\phi=\pi\), the sine sums
vanish and \(C_{2\pi}(x)=Z(x)\). Subtracting Eq.~(3.2) from
Eq.~(3.3) also cancels their common logarithmic term, giving
\[
 A_\pi(x)-N_\pi(x)
 =2(1+\cos(\pi x))\bigl(Z(x)-C_\pi(x)\bigr).
\]
For \(|x|<1\), the geometric expansion of the denominator in
\(Z-C_\pi\) is absolutely summable. The coefficient of \(x^{2n}\)
in \(x^2(Z-C_\pi)\) is
\[
 \sum_{k\ge1}\frac{1-(-1)^k}{k^{2n+1}}
 =2\sum_{\substack{k\ge1\\ k\ {\rm odd}}}k^{-(2n+1)}
 =(2-4^{-n})\zeta(2n+1).
\]
Combining this with \eqref{eq:normalized-generating} yields
\begin{equation}\label{eq:raghava-comparison}
 G(x)=\frac{\pi x}{\sin(\pi x)}
      \frac{x^2\bigl(A_\pi(x)-N_\pi(x)\bigr)}
           {2(1+\cos(\pi x))},\qquad |x|<1 ,
\end{equation}
with the value at \(x=0\) obtained by continuity.
Thus Raghava's formulas already supply the generating function of the
normalized odd zeta values in \eqref{eq:normalized-generating}.
Equation~\eqref{eq:raghava-comparison} relates the total generating
functions. Theorem~\ref{thm:main} supplies the explicit weakly ordered
series and derives its weights from the exponent-shift recurrence.

\subsection{The first four cases}
All bounds in the specializations below are inclusive, and the innermost harmonic sum uses the smallest index in its term.
\subsection*{Case \texorpdfstring{\(\zeta(3)\)}{zeta(3)}}
Only depth one contributes. The coefficient on the left is \(2-1/4=7/4\).
\begin{align*}
\frac{7}{4}\,\zeta(3)&=
\sum_{k=1}^{\infty}\frac{4^{k}}{k^2\binom{2k}{k}}\left(\sum_{j=k+1}^{2k}\frac1j-\log2+\frac1k\right).\end{align*}
\subsection*{Case \texorpdfstring{\(\zeta(5)\)}{zeta(5)}}
The terms of depths one and two have coefficients \(-\pi^2/3!\) and \(1\), respectively. The term \(r=k\) in the double sum contributes \(1/k+1/r=2/k\) inside the parenthesis.
\begin{align*}
\frac{31}{16}\,\zeta(5)&=
-\frac{\pi^{2}}{6}\sum_{k=1}^{\infty}\frac{4^{k}}{k^2\binom{2k}{k}}\left(\sum_{j=k+1}^{2k}\frac1j-\log2+\frac1k\right)\\ &\quad +\sum_{k=1}^{\infty}\sum_{r=1}^{k}\frac{4^{r}}{k^2r^2\binom{2r}{r}}\left(\sum_{j=r+1}^{2r}\frac1j-\log2+\frac1k+\frac1r\right).\end{align*}
\subsection*{Case \texorpdfstring{\(\zeta(7)\)}{zeta(7)}}
The coefficients at depths one, two, and three are \(\pi^4/5!\), \(-\pi^2/3!\), and \(1\), respectively. In the triple sum the binomial coefficient uses \(u\).
\begin{align*}
\frac{127}{64}\,\zeta(7)&=
\frac{\pi^{4}}{120}\sum_{k=1}^{\infty}\frac{4^{k}}{k^2\binom{2k}{k}}\left(\sum_{j=k+1}^{2k}\frac1j-\log2+\frac1k\right)\\ &\quad -\frac{\pi^{2}}{6}\sum_{k=1}^{\infty}\sum_{r=1}^{k}\frac{4^{r}}{k^2r^2\binom{2r}{r}}\left(\sum_{j=r+1}^{2r}\frac1j-\log2+\frac1k+\frac1r\right)\\ &\quad +\sum_{k=1}^{\infty}\sum_{r=1}^{k}\sum_{u=1}^{r}\frac{4^{u}}{k^2r^2u^2\binom{2u}{u}}\\ &\qquad\quad {}\times \left(\sum_{j=u+1}^{2u}\frac1j-\log2+\frac1k+\frac1r+\frac1u\right).\end{align*}
\subsection*{Case \texorpdfstring{\(\zeta(9)\)}{zeta(9)}}
The coefficients at depths one through four are \(-\pi^6/7!\), \(\pi^4/5!\), \(-\pi^2/3!\), and \(1\), respectively. The diagonal \(k=r=u=v\) is included in the last sum.
\begin{align*}
\frac{511}{256}\,\zeta(9)&=
-\frac{\pi^{6}}{5040}\sum_{k=1}^{\infty}\frac{4^{k}}{k^2\binom{2k}{k}}\left(\sum_{j=k+1}^{2k}\frac1j-\log2+\frac1k\right)\\ &\quad +\frac{\pi^{4}}{120}\sum_{k=1}^{\infty}\sum_{r=1}^{k}\frac{4^{r}}{k^2r^2\binom{2r}{r}}\left(\sum_{j=r+1}^{2r}\frac1j-\log2+\frac1k+\frac1r\right)\\ &\quad -\frac{\pi^{2}}{6}\sum_{k=1}^{\infty}\sum_{r=1}^{k}\sum_{u=1}^{r}\frac{4^{u}}{k^2r^2u^2\binom{2u}{u}}\\ &\qquad\quad {}\times \left(\sum_{j=u+1}^{2u}\frac1j-\log2+\frac1k+\frac1r+\frac1u\right)\\ &\quad +\sum_{k=1}^{\infty}\sum_{r=1}^{k}\sum_{u=1}^{r}\sum_{v=1}^{u}\frac{4^{v}}{k^2r^2u^2v^2\binom{2v}{v}}\\ &\qquad\quad {}\times \left(\sum_{j=v+1}^{2v}\frac1j-\log2+\frac1k+\frac1r+\frac1u+\frac1v\right).\end{align*}

\subsection*{Comparison with published series at the same arguments}
Let \(U_s\) denote the multiple series of depth \(s\) in
\eqref{eq:main}, including its harmonic weight but excluding the
prefactor and the power of \(\pi\). Using the notation of the comparison above, write
\[
 C_m=\sum_{k\ge1} w_k p_m(k),\qquad
 p_m(k)=[z^m]\exp\!\left(\sum_{j=1}^{m}
                          \frac{O_k^{(j)}}{j}z^j\right)
 \quad(m\ge1).
\]
The coefficient formula follows by taking logarithms of the finite
product defining \(p_m(k)\). Terms of degree greater than \(m\) in the
exponent cannot affect this coefficient. Coppo and Candelpergher
\cite[Eq.~(8)]{coppo} use the weight \(w_k/2\). With their parameter
equal to \(2n\), division by \(2n\) gives
\(C_{2n-1}/(4n)=(2-4^{-n})\zeta(2n+1)\).
Thus the following are exact comparisons at a common normalization:
\par\vspace{12pt}
{\centering\small
\begin{tabular}{@{}cclc@{}}
\hline
Value & Common normalization & Expression from \eqref{eq:main}
 & Coppo--Candelpergher \\
\hline
\(\zeta(3)\) & \(\frac74\zeta(3)\)
 & \(U_1\) & \(C_1/4\) \\[3pt]
\(\zeta(5)\) & \(\frac{31}{16}\zeta(5)\)
 & \(U_2-\frac{\pi^2}{6}U_1\) & \(C_3/8\) \\[3pt]
\(\zeta(7)\) & \(\frac{127}{64}\zeta(7)\)
 & \(U_3-\frac{\pi^2}{6}U_2+\frac{\pi^4}{120}U_1\)
 & \(C_5/12\) \\[3pt]
\(\zeta(9)\) & \(\frac{511}{256}\zeta(9)\)
 & \(U_4-\frac{\pi^2}{6}U_3+\frac{\pi^4}{120}U_2-\frac{\pi^6}{5040}U_1\)
 & \(C_7/16\) \\
\hline
\end{tabular}\par}
\vspace{12pt}

\paragraph{At \(\zeta(3)\).}
Coppo and Candelpergher \cite[Eq.~(9)]{coppo}, referring to the
specialization on page 81 of Coppo \cite{coppo2009}, give \(C_1=7\zeta(3)\) with \(p_1(k)=O_k^{(1)}\).
Raghava's formula is closer to the summand in \eqref{eq:main}.
At \(\phi=\pi\), \cite[Eq.~(3.8)]{raghava} gives the sum with
weight \(H_{2k}-H_{k-1}\). Since
\[
 H_{2k}-H_{k-1}=\sum_{j=k+1}^{2k}\frac1j+\frac1k,
 \qquad \sum_{k\ge1}w_k=\frac{\pi^2}{2},
\]
where the value of the weight sum follows from \cite[Eq.~(21), with \(k=1\)]{coppo},
subtracting \(\log 2\sum_{k\ge1}w_k\) recovers exactly \(U_1\).
This specialization is therefore a direct consequence of the earlier formula.

\paragraph{At \(\zeta(5)\).}
The coefficient of \(z^3\) in the exponential gives
\[
 p_3(k)=\frac{(O_k^{(1)})^3+3O_k^{(1)}O_k^{(2)}+2O_k^{(3)}}6.
\]
The terms come respectively from the cube of the linear term, the
product of the linear and quadratic terms, and the cubic term of
the exponent. Equating the two evaluations gives
\[
 U_2=\frac{C_3}{8}+\frac{\pi^2C_1}{24}.
\]
Here the left side has the binomial factor at the inner index \(r\),
whereas the two series on the right have it at their respective outer
indices. For a second comparison, the formula attributed to
Koecher \cite{koecher}, as recorded in
\cite[Eq.~(1--3)]{borwein}, reads
\[
 \zeta(5)=\sum_{k\ge1}\frac{(-1)^{k+1}}{k^3\binom{2k}{k}}
     \left(\frac{2}{k^2}-\frac52\sum_{j=1}^{k-1}\frac1{j^2}\right).
\]
It uses an alternating weight and a strictly truncated harmonic sum.

\paragraph{At \(\zeta(7)\) and \(\zeta(9)\).}
The published formula \cite[Eq.~(8)]{coppo} uses coefficients of
degrees five and seven. Explicitly, for \(m=5,7\) the summand polynomial is
\[
 p_m(k)=\sum_{\substack{b_1,\ldots,b_m\ge0\\
                       b_1+2b_2+\cdots+mb_m=m}}
             \prod_{j=1}^m\frac{(O_k^{(j)}/j)^{b_j}}{b_j!}.
\]
This expansion follows by multiplying the Taylor series of each
exponential \(\exp(O_k^{(j)}z^j/j)\). All the harmonic sums in a product
share the same upper bound \(k\). In our formula the highest-depth sums
use the independent ordered indices \(k\ge r\ge u\) and
\(k\ge r\ge u\ge v\), respectively, and the binomial factor is at
\(u\) or \(v\). Substituting the preceding rows into the third and
fourth rows gives, in particular,
\begin{align*}
 U_3&=\frac{C_5}{12}+\frac{\pi^2 C_3}{48}
                         +\frac{7\pi^4 C_1}{1440},\\
 U_4&=\frac{C_7}{16}+\frac{\pi^2 C_5}{72}
            +\frac{7\pi^4 C_3}{2880}+\frac{31\pi^6 C_1}{60480}.
\end{align*}
These equalities compare the total series. The index structure
describes how the summands differ and by itself does not establish
priority for the general formula.

\subsection*{Numerical check of the first four cases}
We truncate every depth-\(s\) sum at \(r_1\le M=10^6\).
The values in the table are obtained by summing the nested weights
and applying the finite linear combination in Theorem~\ref{thm:main}.
The reference column evaluates the Riemann zeta function separately.
\par\vspace{12pt}
{\centering\small
\begin{tabular}{@{}lrrr@{}}
\hline
Value & Truncated representation & Reference & Tail bound \\
\hline
\(\zeta(3)\) & \(1.202056902653\) & \(1.202056903160\) & \(1.60\times10^{-9}\) \\
\(\zeta(5)\) & \(1.036926670166\) & \(1.036927755143\) & \(1.95\times10^{-5}\) \\
\(\zeta(7)\) & \(1.008348264588\) & \(1.008349277382\) & \(8.20\times10^{-5}\) \\
\(\zeta(9)\) & \(1.002007390482\) & \(1.002008392826\) & \(2.25\times10^{-4}\) \\
\hline
\end{tabular}\par}
\vspace{12pt}
For depth one, the harmonic correction
\(D_r=\sum_{j=r+1}^{2r}j^{-1}-\log 2\) satisfies
\(-1/(2r)\le D_r\le0\). Thus \(0\le D_r+1/r\le1/r\), and the
binomial estimate in Lemma~\ref{lem:convergence} bounds the absolute
depth-one tail by \((4\pi/3)(2/3)M^{-3/2}\).
For depth \(s\ge2\), fix the outermost index and use the same lemma,
enlarging the remaining index ranges to all positive integers. The
absolute tail is at most
\[
 \frac{4\pi}{3}(s+1)\zeta(2)^{s-2}\zeta(3/2)
 \sum_{k>M}k^{-2}
 \le \frac{4\pi}{3}\frac{(s+1)2^{s-2}3}{M}.
\]
The last inequality uses integral comparison for each series.
We multiply these bounds by the absolute values of the corresponding
coefficients on the right-hand side of \eqref{eq:main} and add them.
Dividing the sum by \(2-4^{-n}\) gives a truncation bound for
\(\zeta(2n+1)\), rounded upward in the table. These bounds control truncation. The entries
were computed in floating-point arithmetic without interval rounding.

\end{document}